\documentclass[10pt]{amsart}
\usepackage{dsfont}
\usepackage{amsmath}
\usepackage{amssymb}
\usepackage{graphicx}
\usepackage{amssymb}
\usepackage{amsfonts}
\usepackage{soul}
\usepackage{mathpazo}
\usepackage{color}
\usepackage{yfonts}
\usepackage{paralist}
\usepackage{stmaryrd}
\usepackage{amsxtra}
\usepackage{latexsym,mathrsfs}
\usepackage{verbatim}
\usepackage{mathabx}

\usepackage{epsfig, enumerate}
\usepackage{color}
\usepackage{hyperref}

\newtheorem{theorem}{Theorem}
\newtheorem*{lemma*}{Claim}
\newtheorem{lemma}[theorem]{Lemma}

 \theoremstyle{definition}

\numberwithin{theorem}{section}
\numberwithin{equation}{section}
\definecolor{turquoise}{cmyk}{0.65,0,0.1,0.1}
\definecolor{purple}{rgb}{0.65,0,0.65}
\definecolor{green}{rgb}{0, 0.5, 0}
\definecolor{blue}{rgb}{0, 0, 1}
\definecolor{orange}{rgb}{0.8, 0.6, 0.2}
\definecolor{red}{rgb}{0.8, 0.2, 0.2}
\definecolor{brown}{rgb}{0.5, 0.16, 0.16}

\title{The $1\bmod k$ chromatic index of $d$-degenerate graphs}

\author{Levy Abreu}

\author{Paulo G. Almeida}

\author{R. C. P. Carvalho}

\author{Xu Yang}
\address{Instituto de Computa\c{c}\~ao, Universidade Federal de Alagoas, Macei\'o, Brasil}
\email{lac2@ic.ufal.br, pgalf@ic.ufal.br, rcpcf@ic.ufal.br yang@ic.ufal.br}

\begin{document}

\begin{abstract}
A $1\bmod k$ edge-coloring of a graph is an edge-coloring in which every degree in each color class is congruent to one modulo $k$. We prove that every finite simple $d$-degenerate
graph $G$ satisfies
$\chi'_k(G)\leq k+2d-2$ for all integers
$k\geq2$ and $d\geq1$. Moreover, for every $k\geq 3$, the bound is sharp for \(d=2\), even
for outerplanar graphs.
\end{abstract}

\maketitle

\section{Introduction}

All graphs considered in this paper are finite and simple.
Let $k\ge 2$ be an integer.
A subgraph is called {\it $1\bmod k$} if every vertex degree is
congruent to one modulo $k$.
A $1\bmod k$ edge-coloring of a graph $G$ is a partition of $E(G)$
into $1\bmod k$ subgraphs.
The minimum number of colors in such a coloring is the
\emph{modular chromatic index} of $G$, denoted by $\chi'_k(G)$.
Every proper edge-coloring is a $1\bmod k$ edge-coloring, but the
modular condition allows several incident edges to have the same color.

Pyber~\cite{Pyber1992} initiated the study of this parameter and asked
whether $\chi'_k(G)$ is bounded by a function of $k$ alone.
Scott~\cite{Scott1997} answered this question affirmatively by proving
$\chi'_k(G)\le 5k^2\log k$ and further asked whether a linear bound holds.
Botler, Colucci, and Kohayakawa~\cite{BCK2023} established the first such
bound, namely $\chi'_k(G)\le 198k-101$.
Nweit and Yang~\cite{nweit2024mod} improved it to $177k-93$.
More recently, Berthe, Bonamy, Botler,  Carenini, Colucci, Dumas, Ghasemi, and Viana Neto~\cite{BertheEtAl2026} obtained the bound
$9k+o(k)$ for all $k$, and $7k+o(k)$ when $k$ is odd.
Here the asymptotic terms refer to $k\to\infty$, and the bounds hold
uniformly over all finite simple graphs. On the other hand, 
Botler, Colucci, and Kohayakawa~\cite{BCK2023} also observed that
$\chi'_k(K_{1,k,k})=k+2$.
They conjectured that $\chi'_k(G)\le k+C$ for some absolute constant $C$.
Liu, Xu, and Yang~\cite{liu2026linear} disproved this conjecture,
even for bipartite graphs.
They obtained the lower bound $3k/2$ when $k=2\cdot 3^{m-1}$,
and $3k/2-O((k\log k)^{1/3})$ for every sufficiently large $k$.
Thus any universal bound of the form $\alpha k+o(k)$ must have
$\alpha\ge 3/2$.

A graph is \emph{$d$-degenerate} if every nonempty subgraph has a
vertex of degree at most $d$.
Graphs of bounded degeneracy play an important role in the known
upper bounds for the modular chromatic index. Botler, Colucci, and Kohayakawa~\cite{BCK2023} proved that every $d$-degenerate graph $G$ satisfies
\[
\chi'_k(G)\leq 4d+2k-2.
\]
In \cite[Lemma~9]{BertheEtAl2026}, the authors proved the
upper bound $k+2d+O(\sqrt{d})$ for $d$-degenerate
graphs when $k\geq3$.
We remove the square-root term.

\begin{theorem}\label{thm:degeneracy}
Let $k\geq2$ and $d\geq1$ be integers. Every $d$-degenerate graph $G$ satisfies
\begin{equation}
\chi'_k(G)\leq k+2d-2.
\end{equation}
\end{theorem}

For $d=1$, the bound is sharp because $\chi'_k(K_{1,k})=k$.
Our second result shows that the bound is sharp for
$d=2$ when $k\geq3$.

\begin{theorem}\label{thm:outerplanar}
For every $k\geq3$, there is an outerplanar graph $G_k$ with
$7k-3$ vertices, $7k+6$ edges, and maximum degree $k+2$ such that
$\chi'_k(G_k)=k+2$.
\end{theorem}

Since every outerplanar graph is $2$-degenerate, Theorems~\ref{thm:degeneracy} and~\ref{thm:outerplanar}
imply that, for every $k\ge3$, the maximum of $\chi'_k(G)$ over either
class is exactly $k+2$.

The remainder of the paper is organized as follows.
In Section~2, we prove Theorem~\ref{thm:degeneracy} by processing the vertices in
reverse degeneracy order and applying a list-coloring lemma to the
uncolored edges at each vertex. The only local ingredient is a  list-coloring lemma for a star whose center already has at most $d$ precolored edges with pairwise distinct colors.
In Section~3, we construct an outerplanar graph that attains this bound.  

\section{Proof of the upper bound}

Let $m\geq 0$ be an integer and let $L_1,\ldots,L_m$
be a family of lists of colors. A choice of one color
from each list is \emph{valid} if every chosen color
has multiplicity one modulo $k$. An edge-coloring is valid at a vertex if the
multiplicity of every color appearing on its incident
edges is congruent to one modulo $k$.
\begin{lemma}\label{lem:weighted}
Let $C$ be a set of $p\geq k-1$ colors. Suppose that
$L_i\subseteq C$ and $|L_i|\geq k-1$ for every
$i\in[m]$, and that
\begin{equation}\label{eq:weight}
\sum_{i=1}^m(p+1-|L_i|)<k(p-k+2).
\end{equation}
Then the lists admit a valid choice.
\end{lemma}

\begin{proof}
Define the weight of each list $L_i$ as $p+1-|L_i|$. We proceed by induction on $p$. In the base case $p=k-1$, every list is full and has weight $1$. By~\eqref{eq:weight}, there are fewer than $k$ lists in total. Assigning a distinct color to each list yields a valid choice.

Assume now that $p\geq k$. Call a list {\it deficient} if its size is $k-1$. Any deficient list has weight $p-k+2$. Because the total weight in~\eqref{eq:weight} is strictly less than $k(p-k+2)$, there are at most $k-1$ deficient lists.

Suppose first that some color $c$ belongs to at least $k+1$ lists. Select $k+1$ lists containing $c$, including every deficient list that contains $c$. Assign $c$ to these $k+1$ lists, discard them, and remove $c$ from the available colors and from all remaining lists. Each remaining list still has size at least $k-1$. Since $p - 1$ colors remain, the weight of each remaining list is unchanged if it originally contained $c$ and decreases by one otherwise. Each of the $k+1$ discarded lists had weight at least one, so the new sum of weights is strictly less than $k(p-k+2)-(k+1) < k((p-1)-k+2)$. By the induction hypothesis, the remaining lists admit a valid choice. Because $c$ is chosen $k+1$ times and excluded from the remaining lists, the resulting choice is valid.

Suppose instead that every color appears in at most $k$ lists. Construct an auxiliary bipartite graph $H$ with parts $\{L_1,\ldots,L_m\}$ and $C$, treating the lists as
distinct vertices even if they are identical as sets
of colors. Each $L_i$ is adjacent to $c\in C$ if and
only if $c\in L_i$. A matching in $H$ that saturates $\{L_1,\ldots,L_m\}$ assigns a distinct color to each list, giving a valid choice since every chosen color has multiplicity one.

To verify Hall's condition in $H$, let $W\subseteq\{L_1,\ldots,L_m\}$ be any nonempty subset and let $N_H(W)\subseteq C$ denote its neighborhood in $H$. Recall that at most $k-1$ lists in $W$ are deficient, while all other lists in $W$ have size at least $k$. Hence, there are at least $k|W|-(k-1)$ edges in $H$ between $W$ and $N_H(W)$. On the other hand, since each color appears in at most $k$ lists, every vertex in $N_H(W)$ has degree at most $k$ in $H$, so there are at most $k|N_H(W)|$ edges between $W$ and $N_H(W)$. Consequently, $k|N_H(W)| \geq k|W| - k + 1.$
Because $|N_H(W)|$ and $|W|$ are integers, it follows that $|N_H(W)| \geq |W|$. By Hall's theorem, $H$ admits a matching saturating $\{L_1,\ldots,L_m\}$, completing the proof.
\end{proof}

\noindent\textit{Remark 1.}
The strict inequality in~\eqref{eq:weight} is sharp. Take $k$ identical lists consisting of the same $k-1$ colors. Their total weight is $k(p-k+2)$. Since there are only $k$ lists, every chosen color would have to occur exactly once, which would require $k$ distinct colors.

\noindent\textit{Remark 2.}
In the proof of~\cite[Lemma~9]{BertheEtAl2026}, every remaining list has
size at least $k$ at the final matching step. In the proof above, the
weight condition allows up to $k-1$ lists of size $k-1$. Since each
color occurs in at most $k$ lists at this step, Hall's condition still
holds. We use this flexibility in Lemma~\ref{lem:star} to extend the coloring
at a star with only $k+2d-2$ colors.

\begin{lemma}\label{lem:star}
Let $k\geq2$ and $d\geq1$ be integers. Suppose that at most $d$ edges of a star are precolored with distinct colors from a set of $k+2d-2$ colors. If every uncolored edge has a list of at least $k+d-1$ colors, there is an extension from these lists that is valid at the center. 
\end{lemma}

\begin{proof}

We greedily color additional edges with distinct colors until either $d$ edges or all edges of the star are colored. This is possible because each list contains at least $k+d-1>d-1$ colors. If the whole star is colored and the coloring is valid, we are done. If not all edges have been colored yet, let $A$ be the set of the $d$ colors already used at the center. For each color $c\in A$, we repeatedly assign $c$ to $k$ uncolored edges whose lists contain $c$, until $c$ appears in at most $k-1$ remaining lists, maintaining validity. Afterwards, we will remove $A$ from the lists which still contain colors from $A$ and from the set of available colors, leaving $p=k+d-2$ available colors.

For each remaining uncolored edge $e$, let $L_e$ be its list before deleting $A$ and put $L'_e=L_e\setminus A$. Since $|L_e|\ge k+d-1$ and $|L_e\cap A|\le d$, we have $|L'_e|\ge k+d-1-|L_e\cap A| \ge k-1$, and thus $p+1-|L'_e|\le |L_e\cap A|$. Each color of $A$ occurs in at most $k-1$ remaining
lists, so $\sum_e (p+1-|L'_e|)\leq \sum_e |L_e\cap A|\le d(k-1)<kd=k(p-k+2)$. By Lemma~\ref{lem:weighted}, we can color the remaining edges.
\end{proof}

\begin{proof}[Proof of Theorem~\ref{thm:degeneracy}]

Let $S=(v_1,\ldots,v_n)$ be an ordering of the vertices of $G$ such that each vertex $v_i$ has at most $d$ neighbors $v_j$ with $j>i$. We process the vertices in the reverse order of $S$. We maintain the following invariant throughout the process. First, at every processed vertex, all incident edges are colored and every positive color degree is $1\bmod k$. Second, at every unprocessed vertex, at most $d$ incident edges are colored, and these edges have pairwise distinct colors.

Consider any vertex $v_i$, $1\le i\le n$. By the invariant, $v_i$ has at most $d$ precolored edges, with pairwise distinct colors. For each uncolored edge $v_iv_j$ with $j<i$, we form its list $L$ by deleting from the set of $k+2d-2$ colors the colors already present at $v_j$. Since $v_j$ is unprocessed, it has at most $d-1$ other adjacent vertices $v_\ell$ besides $v_i$ such that $\ell>j$, so there are at most $d-1$ colors already present at $v_j$. Hence, $|L|\ge (k+2d-2)-(d-1)=k+d-1$. By Lemma~\ref{lem:star}, we can color all remaining
edges incident to $v_i$ so that the coloring is valid
at $v_i$. Moreover, since at most one edge is newly
colored at each such $v_j$, and its color is chosen
from $L$, which excludes the colors already used at
$v_j$, the invariant is preserved. Thus, after processing all vertices, we obtain a $1 \bmod k$ edge-coloring with at most $k+2d-2$ colors.
\end{proof}

\section{Sharpness for two-degenerate graphs}

Fix $k \ge 3$. The construction is based on the following observation. In a valid coloring with at most $k+1$ colors, a vertex of degree $k+2$ has color degrees $k+1$ and $1$. We call the color appearing $k+1$ times its {\it majority} color and the single edge with the other color an {\it exceptional incidence}; hence each such vertex has exactly one exceptional incidence. Vertices of degree at most three are properly colored.

We now construct a graph $G_k$ that admits no
$1\bmod k$ edge-coloring with at most $k+1$ colors.

\begin{figure}[!h]
    \centering
    \includegraphics[width=0.55\textwidth]{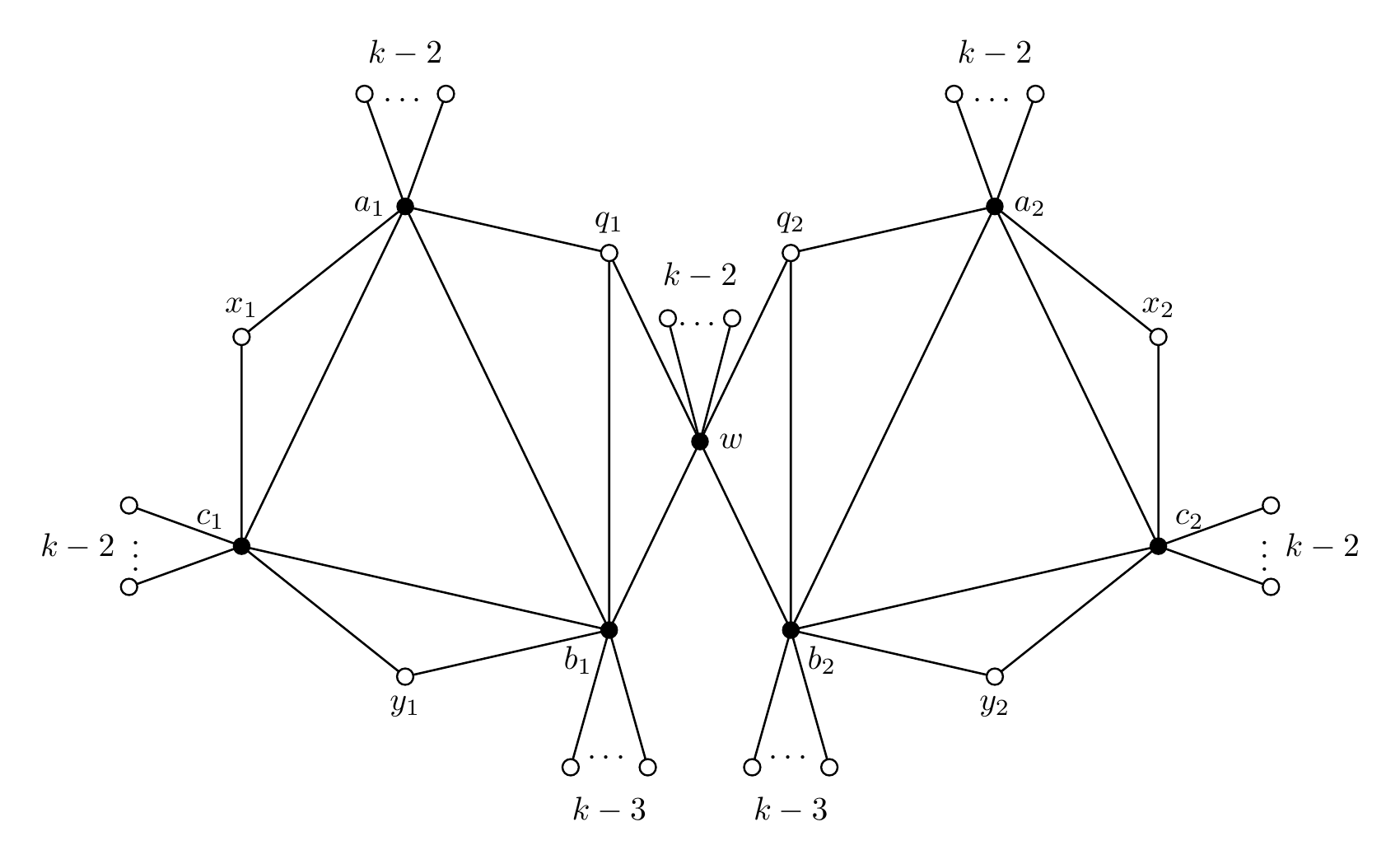}
    \caption{The extremal graph $G_k$.}
    \label{fig:figura}
\end{figure}

The construction proceeds as follows. First take a vertex $w$ and attach $k-2$ pendant vertices to it. Next, introduce twelve vertices
$a_i,b_i,c_i,q_i,x_i,y_i$, where $i\in\{1,2\}$,
and add the following edges:
\begin{equation}\label{eq:example-edges}
a_ib_i,\ a_ic_i,\ b_ic_i,\
a_iq_i,\ b_iq_i,\ 
q_iw,\ b_iw,\ 
x_ia_i,\ x_ic_i,\ 
y_ib_i,\ y_ic_i.
\end{equation}
The two lobes intersect only at the vertex $w$. Additionally, attach $k-2$ pendant vertices to each of $a_i$ and $c_i$ and $k-3$ pendant vertices to each of $b_i$. Call the resulting graph $G_k$. Consequently, the vertices $w$, $a_i$, $b_i$, and $c_i$ have degree $k+2$, the vertices $x_i$ and $y_i$ have degree $2$ and each vertex $q_i$ has degree $3$, so $G_k$ has $7k-3$ vertices and $7k+6$ edges. Moreover, $G_k$ is outerplanar: each lobe $i$ is built from the triangle $wb_iq_i$ by successively attaching degree-$2$ vertices across outer boundary edges ($a_i$ to $b_iq_i$, $c_i$ to $a_ib_i$, $x_i$ to $a_ic_i$, and $y_i$ to $b_ic_i$). Identifying the two lobes at $w$ and adding pendant
vertices preserve outerplanarity. Hence, $G_k$ is also $2$-degenerate.

\begin{proof}[Proof of Theorem~\ref{thm:outerplanar}]
Suppose for contradiction that $G_k$ admits a $1\bmod k$ edge-coloring $\varphi$ with at most $k+1$ colors. 
Fix one lobe and omit its subscripts. 

Suppose that $\varphi(bw)=\varphi(qw)$. Since $q$ has degree three, its incident edges
have pairwise distinct colors. In particular,
$\varphi(bq)\ne\varphi(qw)=\varphi(bw)$. Hence one of $bq$ and $bw$ is the unique exceptional
edge at $b$, and $ab$, $bc$, and $by$ all receive
the majority color at $b$, which belongs to
$\{\varphi(bq),\varphi(qw)\}$. Since \(\varphi(aq)\) differs from both
colors in this set, \(\varphi(aq)\ne\varphi(ab)\). One of \(aq,ab\) is therefore
exceptional at \(a\), so \(\varphi(ac)=\varphi(ax)\). Since $x$ has degree two, we have
$\varphi(ax)\ne\varphi(cx)$ and hence
$\varphi(ac)\ne\varphi(cx)$.
Likewise, since $y$ has degree two and
$\varphi(bc)=\varphi(by)$, we obtain
$\varphi(bc)\ne\varphi(cy)$.
Each of the disjoint pairs $\{ac,cx\}$ and $\{bc,cy\}$
must therefore contain an exceptional edge at $c$,
a contradiction. Thus $\varphi(bw)\ne\varphi(qw)$. Applying this
conclusion to both lobes forces two exceptional edges at \(w\), again a
contradiction.

 Hence every valid $1\bmod k$ edge-coloring of $G_k$ requires at least $k+2$ colors. Since $G_k$ is $2$-degenerate, Theorem~\ref{thm:degeneracy} guarantees a valid $1\bmod k$ edge-coloring with at most $k+2$ colors, and we conclude that $\chi'_k(G_k) = k+2$.
\end{proof}

\bibliographystyle{amsplain}
\bibliography{degenerate}

\end{document}